\documentclass[11pt]{article}
\usepackage[T1]{fontenc}
\usepackage[utf8]{inputenc}
\usepackage{lmodern}
\usepackage[letterpaper,hmargin=0.85in,vmargin=0.95in]{geometry}
\usepackage{amsmath,amssymb,amsthm,mathtools,needspace,accsupp}
\usepackage[hidelinks]{hyperref}
\usepackage{microtype}
\newtheorem{theorem}{Theorem}[section]
\newtheorem{lemma}[theorem]{Lemma}
\newtheorem{corollary}[theorem]{Corollary}

\newenvironment{keywords}{\par\smallskip\noindent\small\textbf{Keywords: }\ignorespaces}{\par}
\newenvironment{MSCcodes}{\par\smallskip\noindent\small\textbf{MSC codes: }\ignorespaces}{\par\medskip}
\newcommand{\email}[1]{\href{mailto:#1}{#1}}
\let\originalmu\mu
\renewcommand{\mu}{{\BeginAccSupp{method=hex,unicode,ActualText=03BC}\originalmu\EndAccSupp{}}}
\date{}

\DeclareMathOperator{\tr}{tr}
\DeclareMathOperator{\rank}{rank}
\newcommand{\norm}[1]{\left\lVert#1\right\rVert}
\newcommand{\kp}{K_{\mathrm{peak}}}
\newcommand{\kq}{K_{\mathrm{quad}}}
\allowdisplaybreaks[2]
\title{Sharp similarity bounds for transient peaks of matrix powers and exponentials }
\author{Xing Li\thanks{Center for Control Theory and Guidance Technology, Harbin Institute of Technology, Harbin 150001, China (\email{pipipi1919810@gmail.com}, \email{binzhou@hit.edu.cn}).}
\and Bin Zhou\footnotemark[2]\thanks{Corresponding author.}}
\hypersetup{pdftitle={Sharp similarity bounds for transient peaks of matrix powers and exponentials}}
\begin{document}
\maketitle
\begin{abstract}
For stable matrices of fixed order and fixed minimal polynomial degree at least two, the supremum of the ratio of the optimal quadratic Lyapunov bound to the peak Euclidean norm is twice the degree minus two. We characterize the sequences of minimal polynomials for which the corresponding suprema approach this value for powers and exponentials. For powers with a fixed positive spectral margin the worst ratio grows as the square root of the degree. At fixed order and degree, as the ratio approaches its supremum, the relative error of the lower bound from double averaging vanishes. For matrices of variable order with rational entries, deciding whether the peak exceeds a rational threshold is NP hard. Unless P equals NP, the optimal exponents in the order are one half for upper and one quarter for bilateral approximation.
\end{abstract}


\section{Introduction}
Powers of a Schur stable matrix and exponentials of a Hurwitz matrix may grow before decaying. How much can the best quadratic Lyapunov bound overestimate their peak Euclidean norm?

At a prescribed decay rate the least prefactor is the peak for a shifted generator. Hinrichsen, Plischke, and Wirth~\cite[Problem 6.3, 1(b)]{hpw} asked how conservative computable bounds can be. Plischke~\cite[Problems 3.41, 3.42 and Proposition 4.10]{plischke} studied optimal metrics for real upper triangular matrices of order two with distinct negative eigenvalues. For prefactors at optimal decay in dimension two see \cite{aas}. The metric condition number bounds the squared peak~\cite{wm07}.

In fixed dimension the Kreiss theorem relates uniform bounds on powers, Kreiss constants and Lyapunov condition factors~\cite{kreiss}~\cite[Theorem 10.2]{lewis}. The scalar polynomial bound on the unit disk lies between the power bound and the least complete polynomial bound. The latter equals the least condition number of a similarity to a contraction~\cite{paulsen,paulsencb} and can exceed the scalar bound~\cite[section 3]{cgh}.

We compress the Stein dual by the minimal polynomial recurrence and obtain a positive semidefinite solution of rank strictly below the degree. This gives a strict bound with a sharp constant. Decay scales and weighted phase differences characterize when the supremum for a prescribed minimal polynomial approaches this constant.

Mitchell~\cite{mit20,mit21} computed Kreiss constants. Whidborne and Amar~\cite{whidborne} computed the squared peak to prescribed accuracy in finitely many steps. We give approximation guarantees in the binary model and relate the accuracy of double averaging to the loss in the quadratic bound.

\Needspace{10\baselineskip}
\section{Sharp ratios of quadratic bounds to transient peaks}\label{sec:degree}
For $\dot x=A_0x$ and $\max\mathrm{Re}\,\sigma(A_0)<\beta<0$, the least $M$ with $\norm{x(t)}_2\le M\mathrm e^{\beta t}\norm{x(0)}_2$ for all $t\ge0$ and initial states is $\kp(A_0-\beta I)$. For Hurwitz $A$ and Schur stable $T$ of order $n$ put
\begin{align*}
 \kp(A)&=\sup_{t\ge0}\norm{\mathrm e^{tA}}_2,
 &\kq(A)&=\inf_{\substack{P\succ0\\A^{\mathrm H}P+PA\preceq0}}\sqrt{\kappa_2(P)},\\
 M(T)&=\sup_{k\in\mathbb Z_{\ge0}}\norm{T^k}_2,
 &C(T)&=\inf_{\substack{P\succ0\\T^{\mathrm H}PT\preceq P}}\sqrt{\kappa_2(P)}.
\end{align*}
Here $\norm{\cdot}_2,\norm{\cdot}_F$ are the Euclidean (or induced) and Frobenius norms. For invertible $S$, $\kappa_2(S)=\norm S_2\norm{S^{-1}}_2=\sqrt{\kappa_2(S^{\mathrm H}S)}$. With $P=S^{\mathrm H}S$ the constraints make $SAS^{-1}$ dissipative and $STS^{-1}$ contractive. For real data taking real parts preserves feasibility under $I\preceq P\preceq\gamma I$.

Write $m_A,m_T$ for the minimal polynomials and $d(A),d(T)$ for their degrees. Let $\bigoplus_i A_i$ denote a block diagonal sum and $\bigoplus_{j=1}^d\lambda_j$ the diagonal matrix with entries $\lambda_1,\ldots,\lambda_d$ in that order. Inner products are linear in the second argument.

\subsection{Discrete time}
\begin{theorem}\label{thm:degree}
Let $T$ be Schur stable of order $n$, $d=d(T)$. For $d=1$, $T=\lambda I_n$ and $M(T)=C(T)=1$. For fixed $n\ge d\ge2$, over such complex matrices,
\[
 M(T)\le C(T)<2(d-1)M(T),\qquad
 \sup_T\frac{C(T)}{M(T)}=2(d-1).
\]
The supremum is unchanged for matrices diagonalizable over the reals.
\end{theorem}
\begin{proof}[Proof of the upper bound]
Iteration gives $M(T)\le C(T)$. Assume $C(T)>1$. On the real space of Hermitian matrices with inner product $\tr(XY)$, $\mathcal L_T(H)=H-THT^{\mathrm H}$ has adjoint $\mathcal L_T^*(P)=P-T^{\mathrm H}PT$. For the real case see~\cite[author's version, Lemmas 2.6 and 2.7]{meg}. Here we obtain
\begin{align}
 C(T)^2&=\min\{\gamma:I\preceq P\preceq\gamma I,\quad \mathcal L_T^*(P)\succeq0\}\label{eq:primald}\\
 &=\max\{\tr U:U,V,H\succeq0,\quad\tr V=1,\quad\mathcal L_T(H)=V-U\}.\nonumber
\end{align}
Minimize $\tr U+\gamma(1-\tr V)+\tr[P(V-U-\mathcal L_T(H))]$ over free Hermitian $P$ and real $\gamma$. Scaling $P_0=\sum_{k\ge0}(T^k)^{\mathrm H}T^k$ with $\mathcal L_T^*(P_0)=I$ gives strict feasibility for large $\gamma$. Slater's theorem and compact primal sublevels give optimizers in \eqref{eq:primald}. At $\gamma=C(T)^2$, complementary slackness gives $(P-I)U=(\gamma I-P)V=0$ since for $B,D\succeq0$, $\tr(BD)=\norm{B^{1/2}D^{1/2}}_F^2=0$ implies $BD=0$. Thus $X=V^{1/2},Z=U^{1/2}$ have orthogonal ranges, $\norm X_F=1$, $\norm Z_F=C(T)$ and $\mathcal L_T(H)=XX^{\mathrm H}-ZZ^{\mathrm H}$. Let $E$ project orthogonally onto $\operatorname{im}Z$. Stack columns in $\operatorname{vec}$ and define $U_0,V_0\in\mathbb C^{d\times n^2}$ and $\mathcal G$ for $0\le i,j<d$ by
\[
 (U_0)_{i,:}=\operatorname{vec}(ET^iX)^{\mathrm T},\quad
 (V_0)_{i,:}=\operatorname{vec}(ET^iZ)^{\mathrm T},\quad
 \mathcal G(Y)_{ij}=\tr(ET^iY(T^j)^{\mathrm H}E).
\]
For the minimal polynomial $z^d+\sum_{j<d}c_jz^j$ take the companion $S$ with unit superdiagonal and last row $[-c_0,\ldots,-c_{d-1}]$. Let $e_0$ be the first coordinate vector. Then $G=\mathcal G(H)$ is the Gram matrix of the rows $\operatorname{vec}(ET^iH^{1/2})^{\mathrm T}$. By $EX=0,EZ=Z$ and the recurrence on rows and its conjugate on columns,
\begin{align*}
 e_0^{\mathrm T}S^kU_0&=\operatorname{vec}(ET^kX)^{\mathrm T},\qquad
 \norm{e_0^{\mathrm T}S^kU_0}_2\le M(T),\quad \norm{e_0^{\mathrm T}V_0}_2=C(T),\\
 G-SGS^{\mathrm H}&=\mathcal G(H-THT^{\mathrm H})=U_0U_0^{\mathrm H}-V_0V_0^{\mathrm H}.
\end{align*}
For $R=\sum_{k\ge0}S^kV_0V_0^{\mathrm H}(S^k)^{\mathrm H}$ we have $e_0^{\mathrm T}Re_0\ge C(T)^2$. Hence $\{s\ge0:G-sR\succeq0\}$ is compact and contains zero. At its maximum $\tau$, $G_*=G-\tau R$ is singular since otherwise a small increase is feasible. Set $V_*=\sqrt{1+\tau}\,V_0$. Then
\[
 G_*-SG_*S^{\mathrm H}=U_0U_0^{\mathrm H}-V_*V_*^{\mathrm H},\quad
 1\le r_*=\rank G_*\le d-1,\quad \norm{e_0^{\mathrm T} V_*}_2\ge C(T).
\]
The negative $(0,0)$ entry on the right excludes rank zero.
\begin{lemma}\label{lem:rowd}
Let $T\in\mathbb C^{q\times q}$ be Schur stable, let $W\in\mathbb C^{q\times r}$ have full column rank, and let $X,Z\in\mathbb C^{q\times m}$ satisfy
$WW^{\mathrm H}-TWW^{\mathrm H}T^{\mathrm H}=XX^{\mathrm H}-ZZ^{\mathrm H}$.
If a row $w\in\mathbb C^{1\times q}$ satisfies $wX=0$ and $wZ\ne0$, then
$\norm{wZ}_2<2r\sup_{k\in\mathbb Z_{\ge0}}\norm{wT^kX}_2$.
\end{lemma}
The lemma is proved in Appendix~\ref{app:sharp}. Factor $G_*=WW^{\mathrm H}$ with $r_*$ columns. Applying the lemma to $S,W,U_0,V_*,e_0^{\mathrm T}$ gives $C(T)\le\norm{e_0^{\mathrm T}V_*}_2<2r_*M(T)\le2(d-1)M(T)$.
\end{proof}
In the notation of \cite[section 10]{lewis}, $M(T)=\max\{1,P(T)\}$ and $C(T)=L(T)$. For the reverse inequality $L(T)\le C(T)$, add $\epsilon P_0$ to a feasible metric, scale its extreme eigenvalues to be reciprocal, and let $\epsilon\downarrow0$.

Fix $n\ge d\ge2$. For monic $m$ of degree $d$ in the respective stability domains define, over complex matrices of order $n$ with minimal polynomial $m$,
\[
 \mathcal R_n^{\mathrm d}(m)=\sup_{m_T=m} C(T)/M(T),\qquad \mathcal R_n^{\mathrm c}(m)=\sup_{m_A=m}\kq(A)/\kp(A).
\]
Count roots $\mu_0,\ldots,\mu_{d-1}$ with their multiplicities in $m$.
\begin{theorem}\label{thm:rigid}
Let $m$ range over a sequence of monic Schur polynomials of degree $d$. Order the roots by decreasing $a_j=1-|\mu_j|$. Then $\mathcal R_n^{\mathrm d}(m)\to2(d-1)$ if and only if for each $0\le j<d-1$,
\begin{equation}\label{eq:scales}
 \frac{a_{j+1}}{a_j}\to0,\qquad
 \left|\mu_j-|\mu_j|\frac{\mu_{d-1}}{|\mu_{d-1}|}\right|=o(a_j).
\end{equation}
The first condition ensures that $\mu_{d-1}$ is eventually nonzero.
\end{theorem}
For example, $0\oplus\rho$ with $0<\rho\uparrow1$ satisfies \eqref{eq:scales} but has ratio one.
\subsection{Continuous time}
\begin{theorem}\label{thm:degreec}
Let $A$ be Hurwitz of order $n$, $d=d(A)$. For $d=1$, $A=\lambda I_n$ and $\kp(A)=\kq(A)=1$. For fixed $n\ge d\ge2$, over such complex matrices,
\[
 \kp(A)\le\kq(A)<2(d-1)\kp(A),\qquad
 \sup_A\frac{\kq(A)}{\kp(A)}=2(d-1).
\]
The supremum is unchanged for matrices diagonalizable over the reals.
\end{theorem}
\begin{proof}[Proof of the upper bound]
The scalar case is immediate. For $d\ge2$, continuous metrics are feasible for every sample $\mathrm e^{hA}$ by integration. First we prove
\begin{equation}\label{eq:sample}
 \kp(A)\le\kq(A),\qquad
 \lim_{h\downarrow0}M(\mathrm e^{hA})=\kp(A),\qquad
 \lim_{h\downarrow0}C(\mathrm e^{hA})=\kq(A).
\end{equation}
The first limit follows by dense sampling. Along a sequence realizing the lower limit, take normalized optimal metrics with $P_h\to P$ after extraction. From
\begin{align*}
 I\preceq P_h&\preceq C(\mathrm e^{hA})^2I\preceq\kq(A)^2 I,\\
 0&\succeq\frac{\mathrm e^{hA^{\mathrm H}}P_h\mathrm e^{hA}-P_h}{h}
 \longrightarrow A^{\mathrm H}P+PA
\end{align*}
we get $\kq(A)\le\sqrt{\kappa_2(P)}\le\liminf_{h\downarrow0}C(\mathrm e^{hA})\le\kq(A)$.
For small $h>0$, exponentiation separates distinct roots and preserves Jordan block sizes since its derivative never vanishes. Thus $d(\mathrm e^{hA})=d$ and Theorem~\ref{thm:degree} gives the nonstrict bound. Equality forces $\mathcal R_n^{\mathrm d}(m_{\mathrm e^{hA}})\to2(d-1)$ by \eqref{eq:sample}. But for the two largest $a_j=-\mathrm{Re}\,\mu_j$ the ratio $(1-\mathrm e^{-ha_1})/(1-\mathrm e^{-ha_0})\to a_1/a_0>0$, contrary to \eqref{eq:scales}. The discrete necessity proof in Appendix~\ref{app:rigid} uses only the discrete bound and its realization.
\end{proof}
\begin{theorem}\label{thm:rigidc}
Let $m$ range over a sequence of monic Hurwitz polynomials of degree $d$. Order the roots by decreasing $a_j=-\mathrm{Re}\,\mu_j$. Then $\mathcal R_n^{\mathrm c}(m)\to2(d-1)$ if and only if for each $0\le j<d-1$,
\[
 \frac{a_{j+1}}{a_j}\to0,\qquad
 |\mathrm{Im}(\mu_j-\mu_{d-1})|=o(a_j).
\]
\end{theorem}
For Theorems~\ref{thm:rigid} and~\ref{thm:rigidc}, see Appendix~\ref{app:sharp} for sufficiency and sharpness and Appendix~\ref{app:rigid} for necessity.
\subsection{Discrete spectral margin}\label{sec:margin}
For $\mathbb F\in\{\mathbb R,\mathbb C\}$, $n\ge d\ge2$ and $0<\delta\le1$, set
\[
 F^{\mathbb F}_{n,d}(\delta)=\sup\left\{\frac{C(T)}{M(T)}:T\in\mathbb F^{n\times n},\ \rho(T)\le1-\delta,\ d(T)=d\right\}.
\]
Write $a\lesssim b$ if $a\le Cb$ for an absolute constant $C$, and $a\asymp b$ if $a\lesssim b$ and $b\lesssim a$.

\begin{theorem}\label{thm:margin}
Over either field, $F^{\mathbb F}_{n,d}(\delta)\asymp\sqrt{d\min\{d,1+\log(1/\delta)\}}$. Real matrices with spectrum in $[0,1-\delta]$ give the lower bound. If $\lambda_1,\ldots,\lambda_d$ are the roots of the minimal polynomial of $T$ counted with multiplicity, then
\[
 \frac{C(T)}{M(T)}\lesssim\sqrt{d\bigl(1+\log(\mathcal B/d)\bigr)},\qquad
 \mathcal B=\max_{|z|=1}\sum_{j=1}^d\frac{1-|\lambda_j|^2}{|1-\lambda_jz|^2}.
\]
\end{theorem}

The Wiener to $H^2$ bound of order $\sqrt{d/\delta}$ in \cite[Theorem 2]{bz23} has matching examples for fixed $\delta$ and large $d$~\cite[Theorem 2]{abz}. Appendix~\ref{app:margin} treats the matrix ratio uniformly in both parameters and fields.

\section{Computational complexity}\label{sec:complexity}
In the binary Turing model let $L$ be the bit length of the stable input matrix with rational entries, $p\ge1$ an integer and $0<\eta<1$ rational. Elimination on powers starting at $I$ gives the degree in polynomial time. For peak $K$ and factor $a\ge1$, rational $y$ is an upper or bilateral approximation if $K\le y\le aK$ or $K/a\le y\le aK$, respectively.
For $t>0$ and integers $m\ge1$, put
\begin{equation}\label{eq:doubleavg}
 G_A(t)=\frac1{t^2}\int_0^t\int_0^t
 \mathrm e^{(u+v)A^{\mathrm H}}\mathrm e^{(u+v)A}\,\mathrm du\,\mathrm dv,
 \qquad W_A=\sup_{t>0}\sqrt{\norm{G_A(t)}_2}.
\end{equation}
\begin{equation}\label{eq:doubleavgd}
 G_T(m)=\frac1{m^2}\sum_{i,j=0}^{m-1}(T^{i+j})^{\mathrm H}T^{i+j},
 \qquad W_T=\sup_{m\ge1}\sqrt{\norm{G_T(m)}_2}.
\end{equation}
\begin{theorem}\label{thm:average}
For Hurwitz $A$ and Schur stable $T$,
\[
W_A\le\kp(A)\le\sqrt{d(A)}\,W_A,\qquad W_T\le M(T)\le\sqrt{d(T)}\,W_T .
\]
With rational entries and corresponding degree $d$, upper and bilateral factors $(1+\eta)\sqrt d$ and $(1+\eta)d^{1/4}$ are attainable in time polynomial in $L$, the bit length of $\eta$, and $1/\eta$. In the same time one can return a rational lower bound $L_{\rm low}\le W\le(1+\eta/8)^2L_{\rm low}$ for $W=W_A$ or $W_T$, respectively.
\end{theorem}
For sharpness in discrete time take $T=\ell J$ with $\ell>1$, $Je_i=e_{i+1}$ for $1\le i<d$, $Je_d=0$. The power $T^{d-1}$ and metric $\bigoplus_{j=1}^d\ell^{2(d-j)}$ give $M(T)=C(T)=\ell^{d-1}$. In \eqref{eq:doubleavgd} the fraction with $i+j=d-1$ is $\min(d,\max(0,2m-d))/m^2\le1/d$ with equality at $m=d$. All other terms divided by $M(T)^2$ have norm at most $\ell^{-2}$. Thus $M(T)/W_T\to\sqrt d$. See Appendix~\ref{app:alg} for the theorem.

For scalar output nonnegativity and recurrence zeros see \cite[Theorem 16]{bdjb10} and \cite[Theorem 6]{abv17}. Appendix~\ref{app:hard} encodes a uniform phase gap in the operator norms of strictly stable rational matrices.
\begin{theorem}\label{thm:hard}
Given a stable matrix with rational entries and a rational threshold $c$, both in binary, deciding $\kp(A)>c$ or $M(T)>c$ is NP hard for Hurwitz $A$ and Schur stable $T$, respectively. Unless $\mathrm P=\mathrm{NP}$, neither peak can be approximated in polynomial time with the following factors for fixed $\varepsilon$:
\[
 \text{upper}\quad n^{1/2-\varepsilon}\quad(0<\varepsilon<1/2),\qquad
 \text{bilateral}\quad n^{1/4-\varepsilon}\quad(0<\varepsilon<1/4).
\]
\end{theorem}
Since $d\le n$, the exponents $1/2$ and $1/4$ are optimal in $n$ unless $\mathrm P=\mathrm{NP}$.
\begin{corollary}\label{cor:link}
For Hurwitz $A$ and Schur stable $T$ with respective degrees at least two,
\begin{equation}\label{eq:tradeoff}
\begin{aligned}
\kq(A)^2&\le 2(d(A)-1)^2\bigl(\kp(A)^2+W_A^2\bigr),\\
C(T)^2&\le 2(d(T)-1)^2\bigl(M(T)^2+W_T^2\bigr).
\end{aligned}
\end{equation}
In either domain write $K,W,d$ for the corresponding peak, average bound and degree. If the quadratic bound is at least $2(d-1)(1-\varepsilon)K$, $0\le\varepsilon\le1$, then $1-W^2/K^2\le4\varepsilon-2\varepsilon^2$.
\end{corollary}
Thus for fixed $n,d$ as $\varepsilon\to0$, $W/K\to1$ and also $L_{\rm low}/K\to1$ if $\eta\to0$. Appendix~\ref{app:rigid} proves \eqref{eq:tradeoff}.

\section{Conclusion}
The sharp loss grows linearly in the minimal polynomial degree and drops to square root order under a fixed discrete spectral margin. Near maximal loss, double averaging recovers the peak asymptotically. For general spectra the approximation exponents in the matrix order are optimal unless P equals NP.

\appendix

\section{Unitary realization and sharpness}\label{app:sharp}
\begin{proof}[Proof of Lemma~\ref{lem:rowd}]
The row Gram matrices of $[TW\ \ X]$ and $[W\ \ Z]$ coincide, so for some unitary $\mathcal U$,
\[
 [TW\ \ X]\mathcal U=[W\ \ Z],\qquad
 \mathcal U=\begin{bmatrix}L&B\\ C&D_0\end{bmatrix},\qquad L\in\mathbb C^{r\times r}.
\]
Thus $W=TWL+XC$ and $Z=TWB+XD_0$. Since $\norm L_2\le1$ and $\rho(T)<1$, iteration gives the absolutely convergent series
\begin{equation}\label{eq:series}
 Z=XD_0+\sum_{k\ge1}T^kXCL^{k-1}B.
\end{equation}
Telescoping with $C^{\mathrm H}C=I-L^{\mathrm H}L$ and $BB^{\mathrm H}=I-LL^{\mathrm H}$ gives
$\sum_{j=0}^{N-1}\norm{CL^j}_F^2=\sum_{j=0}^{N-1}\norm{L^jB}_F^2=r-\norm{L^N}_F^2$.
The direct term vanishes after multiplication by $w$, so $B\ne0$. Following Boyd and Doyle~\cite[proof of Theorem 2, (3.4)]{bd87}, split by parity and apply the Cauchy inequality for $p=0,1$:
\[
 \sum_{j\ge0}\norm{CL^{2j+p}B}_2
 \le\sum_{j\ge0}\norm{CL^j}_F\norm{L^{j+p}B}_F
 \le\sqrt{r(r-p\norm B_F^2)}.
\]
The two bounds sum to less than $2r$. Apply \eqref{eq:series}.
\end{proof}

\begin{proof}[Sufficiency in Theorems~\ref{thm:rigidc} and~\ref{thm:rigid}]
The scale conditions make the roots eventually distinct. Set $r=d-1$. Order the roots from slow to fast as $\lambda_j=\mu_{d-j}$, $1\le j\le d$. Put $s_0=s_d=0$, $s_j=(-1)^{j-1}/[2(d-1)]$ for $1\le j<d$ and $p_j=s_j-s_{j-1}$. Then $\sum p_j=0$ and $\sum|p_j|=1$. Set
\[
 u_j=\sqrt{|p_j|},\qquad v_j=\operatorname{sgn}(p_j)u_j,\qquad
 V_\ell=I+(\ell-1)uu^{\mathrm T}+(\ell^{-1}-1)vv^{\mathrm T},\quad \ell>1.
\]
Since $u,v$ are orthonormal, take $A$ or $T$ equal to $V_\ell(\bigoplus_{j=1}^d\lambda_j)V_\ell^{-1}$. In operator norm, uniformly on bounded sets of $R$,
\begin{equation}\label{eq:scaling}
 \ell^{-2}V_\ell R V_\ell^{-1}=uv^{\mathrm T}(u^{\mathrm T}Rv)+O(\ell^{-1}).
\end{equation}
Subtract $\mathrm i\mathrm{Im}\,\mu_r$ from the continuous roots or multiply the discrete roots by $\bar\mu_r/|\mu_r|$. Neither peak nor quadratic bound changes. For $j<r$ the phase conditions and $k(1-a_j)^{k-1}\le1/a_j$ for $k\ge1$ ($0^0=1$) give
\begin{align*}
 \sup_{t\ge0}\mathrm e^{-a_jt}|\mathrm e^{\mathrm i t\mathrm{Im}(\mu_j-\mu_r)}-1|
 &\le|\mathrm{Im}(\mu_j-\mu_r)|/a_j=o(1),\\
 \sup_{k\ge1}|(\mu_j\bar\mu_r/|\mu_r|)^k-|\mu_j|^k|
 &\le|\mu_j-|\mu_j|\mu_r/|\mu_r||/a_j=o(1).
\end{align*}
For $x_j=\mathrm e^{-a_{d-j}t}$ or $(1-a_{d-j})^k$ and $x_{d+1}=0$, $1\ge x_1\ge\cdots\ge x_d\ge0$. Thus $|\sum p_jx_j|=|\sum s_j(x_j-x_{j+1})|\le1/(2r)$. By \eqref{eq:scaling}, each peak divided by $\ell^2$ has limit superior at most $1/(2r)+C_d/\ell$ for fixed $\ell$, with $C_d$ independent of $\ell$.

Eigenvector coordinates give $\kq(A),C(T)\le\ell^2$. Fix $\ell$ and take an optimal metric $I\preceq P\preceq\gamma I$ with $\gamma=\kappa_2(P)$. Put $G=V_\ell^{\mathrm T}PV_\ell$. Principal minors of order two in the metric inequality give
\[
 \frac{|G_{ij}|}{\sqrt{G_{ii}G_{jj}}}\le
 \begin{cases}
 \dfrac{2\sqrt{|\mathrm{Re}\lambda_i\mathrm{Re}\lambda_j|}}
 {|\bar\lambda_i+\lambda_j|}&\text{continuous time},\\[5pt]
 \dfrac{\sqrt{(1-|\lambda_i|^2)(1-|\lambda_j|^2)}}{|1-\bar\lambda_i\lambda_j|}&\text{discrete time}.
 \end{cases}
\]
For $i\ne j$ the bound tends to zero, so $G_0=\bigoplus_jG_{jj}$ satisfies $G_0^{-1/2}GG_0^{-1/2}\to I$. Since $|u_j|=|v_j|$,
$\ell^2\le u^{\mathrm T}Gu\le(1+o(1))v^{\mathrm T}Gv\le(1+o(1))\gamma/\ell^2.$
Hence $\sqrt\gamma\to\ell^2$. Adjoining a scalar block at an existing root preserves degree and peak, and preserves the optimum by restriction and extension of metrics by the identity. Thus for $\ast\in\{\mathrm d,\mathrm c\}$, $\liminf_{\nu\to\infty}\mathcal R_n^\ast(m_\nu)\ge(1/(2r)+C_d/\ell)^{-1}$ for every fixed $\ell>1$. Let $\ell\to\infty$.
\end{proof}

With $a_j=s^{-j-1}$, $s\to\infty$, take roots $-a_j$ or $1-a_j$, respectively. These real examples prove sharpness in Theorems~\ref{thm:degreec} and~\ref{thm:degree}. For fixed size $n\ge2$ alone the supremum is $2(n-1)$.

\section{Spectra approaching the sharp bound}\label{app:rigid}
For necessity in Theorem~\ref{thm:rigid} put $r=d-1$. From any subsequence extract further so that all scale ratios and normalized angles used below have extended limits, ordering scales first. This suffices since any failure persists on some subsequence. Here $a\ll b$ means $a/b\to0$, and comparison constants may depend on fixed subsequence bounds.

\paragraph{Scalar reduction}
Choose $T$ with $m_T=m$ and $C(T)/M(T)=\mathcal R_n^{\mathrm d}(m)+o(1)\to2r$. Embed the joint row span of $U_0,V_*$ isometrically in $\mathbb C^{2d}$. Gram products persist, so Lemma~\ref{lem:rowd} forces $r_*=r$ eventually. Rebuild $\mathcal U$ in Appendix~\ref{app:sharp} on $\mathbb C^{r+2d}$ with these rows. Set
\[
 Y_k=e_0^{\mathrm T}S^kU_0/M(T),\qquad
 H(z)=D_0+zC(I-zL)^{-1}B=\sum_{k\ge0}H_kz^k.
\]
By \eqref{eq:series}, $Y_0=0$ and $\norm{Y_k}_2\le1$, the norm of $\sum_{k\ge1}Y_kH_k$ lies between $C(T)/M(T)$ and $2r$. Right multiply $B,D_0,V_*$ by a unitary $Q$ making the first component of this sum equal to its norm. Use the resulting blocks below. For columns $J$, parity splitting gives
\begin{align*}
 \sum_{k\ge1}\norm{(H_k)_{:,J}}_2
 &\le\sum_{p=0}^1\sum_{m\ge0}\norm{CL^m}_F\norm{L^{m+p}B_{:,J}}_F
 \le2\sqrt{r\sum_{m\ge0}\norm{L^mB_{:,J}}_F^2},\\
 r-o(1)&\le\sum_{m\ge0}\norm{L^mB_{:,1}}_2^2
 \le\sum_{m\ge0}\norm{L^mB}_F^2=r-\lim_{N\to\infty}\norm{L^N}_F^2\le r .
\end{align*}
If $\rho(L)=1$, then $\norm{L^N}_F\ge1$, so eventually $\rho(L)<1$. The parity estimate in Lemma~\ref{lem:rowd} gives
\[
 2r-o(1)\le r+\sqrt{r(r-\norm B_F^2)}
 \quad\Longrightarrow\quad B\to0,\quad LL^{\mathrm H}\to I,\quad D_0^{\mathrm H}D_0\to I .
\]
Choose unitary $Q_0$ by polar decomposition so $Q_0D_0\to I$. Left multiply the current $\mathcal U$ by $I_r\oplus Q_0$ and replace $Y_k$ by $Y_kQ_0^{\mathrm H}$. This replaces $H$ by $Q_0H$ and preserves $Y_kH_k$. For $J=\{2,\ldots,2d\}$ the energy $\sum_m\norm{L^mB_{:,J}}_F^2\le r-\sum_m\norm{L^mB_{:,1}}_2^2=o(1)$, and now $D_0\to I$.

For $|z|=1$ set $v=(I-zL)^{-1}Bx$. Since $\mathcal U\left[\begin{smallmatrix}zv\\x\end{smallmatrix}\right]=\left[\begin{smallmatrix}v\\H(z)x\end{smallmatrix}\right]$, $H(z)$ is unitary. Write $\norm f_{\mathrm W}=\sum_{k\in\mathbb Z}|\hat f(k)|$, so $\norm{fg}_{\mathrm W}\le\norm f_{\mathrm W}\norm g_{\mathrm W}$ and $\norm{\bar f}_{\mathrm W}=\norm f_{\mathrm W}$. Denote entries of $H(z)$ by $H_{ij}(z)$ and cofactors in column one by $C_{i1}$. In fixed dimension the column bounds and the inverse formula on the circle give
\begin{align*}
 \norm{H_{i1}}_{\mathrm W}&=O(1),\qquad \norm{H_{ij}-\delta_{ij}}_{\mathrm W}=o(1)\quad(j>1),\\
 \norm{\det H}_{\mathrm W}&=O(1),\qquad \norm{C_{i1}-\delta_{i1}}_{\mathrm W}=o(1),\\
 H_{i1}&=(\det H)\bar C_{i1},\qquad
 \norm{H_{i1}-\delta_{i1}\det H}_{\mathrm W}=o(1).
\end{align*}

Let $\lambda_j$ be the eigenvalues of $L$. Since $LL^{\mathrm H}\to I$, $b_j=1-|\lambda_j|\to0$. Multiplication and the Schur complement of the leading block give
\begin{align*}
 \begin{bmatrix}zL-I&zB\\ C&D_0\end{bmatrix}\mathcal U^{\mathrm H}
 &=\begin{bmatrix}zI-L^{\mathrm H}&-C^{\mathrm H}\\0&I\end{bmatrix},\\
 \det(zL-I)\det H(z)&=\det(\mathcal U)\det(zI-L^{\mathrm H}).
\end{align*}
Thus $\det H=(-1)^r\det(\mathcal U)h$ with
\[
 h(z)=\prod_{j=1}^r h_j(z)=\sum_{k\ge0}h[k]z^k,\qquad
 h_j(z)=\frac{z-\bar\lambda_j}{1-\lambda_j z}.
\]
Set $\chi=(-1)^r\det\mathcal U$ and $y_k=\chi(Y_k)_1$. Replacing column one by $\chi h e_1$ costs at most $\sum_i\norm{H_{i1}-\delta_{i1}\chi h}_{\mathrm W}=o(1)$ in the first component of the sum. Thus $y_k$ obeys the recurrence of $m$ and
\begin{equation}\label{eq:sat}
 y_0=0,\quad |y_k|\le1,\quad \sum_{k\ge1} y_k h[k]\longrightarrow 2r.
\end{equation}

\paragraph{Time scales of the factors}
Write $f[m]$ for Taylor coefficients and $\norm f_{H^2}$ for their Euclidean sequence norm. Put
\[
 g_j(z)=\frac{\sqrt{1-|\lambda_j|^2}}{1-\lambda_jz},\quad
 u_j=g_j\prod_{l<j}h_l,\quad v_j=g_j\prod_{l>j}h_l.
\]
Since $|h_l|=1$ on $|z|=1$, $\norm{u_j}_{H^2}=\norm{v_j}_{H^2}=1$. Telescoping the product difference and comparing coefficients gives
\begin{align*}
 \frac{h(z)-h(w)}{z-w}
 &=\sum_j u_j(z)v_j(w),\qquad h[m+n+1]=\sum_j u_j[m]v_j[n],\\
 \sum_{k\ge1}y_kh[k]
 &=\sum_{j=1}^r\sum_{p=0}^1\sum_{m\ge0}y_{2m+1+p}u_j[m]v_j[m+p].
\end{align*}
Each inner sum has modulus at most one by Cauchy's inequality. Thus \eqref{eq:sat} gives, in any ordering and for $p=0,1$,
\begin{equation}\label{eq:pair}
 \sum_{m\ge0}y_{2m+1+p}u_j[m]v_j[m+p]\longrightarrow1.
\end{equation}
Put $j$ first, so $u_j=g_j$. By \eqref{eq:pair} with $p=0$, $1-o(1)\le\sum_m|g_j[m]v_j[m]|\le1$. Thus for the energy $E_N$ of the first $N$ coefficients, Cauchy's inequality gives
\[
 \sup_N|E_N(v_j)-E_N(g_j)|\le2\Big(\sum_m(|v_j[m]|-|g_j[m]|)^2\Big)^{1/2}=o(1).
\]
In $v_j$ multiply first by any $h_l$ with $l\ne j$. For input $x$ and $s_0=0$ the unitary recursion
\[
 s_{m+1}=\lambda_l s_m+\sqrt{1-|\lambda_l|^2}\,x_m,\quad
 (h_l x)[m]=\sqrt{1-|\lambda_l|^2}\,s_m-\bar\lambda_l x_m,
\]
gives $E_N(x)-E_N(h_lx)=|s_N|^2\ge0$. Hence for $x=g_j$,
\[
 \sup_{N\ge1}\sqrt{(1-|\lambda_l|^2)(1-|\lambda_j|^2)}
 \left|\sum_{m=0}^{N-1}\lambda_l^{N-1-m}\lambda_j^m\right|\longrightarrow0.
\]
If $b_l\asymp b_j$ and $|\arg(\lambda_l/\lambda_j)|=O(b_j)$, take a small fixed $c>0$ and $N=\lfloor c/b_j\rfloor$. The terms span an angle below $\pi/2$. The modulus of the sum is at least $N\min(|\lambda_l|,|\lambda_j|)^{N-1}/\sqrt2\gtrsim N$, contradicting the limit since $N\sqrt{b_lb_j}\asymp1$. Thus for comparable scales the absolute principal argument divided by $b_j$ diverges. Consequently
\begin{align*}
 1-|h_l(\bar\lambda_j)|^2
 &=\frac{(1-|\lambda_l|^2)(1-|\lambda_j|^2)}{|1-\lambda_l\bar\lambda_j|^2}
 \lesssim\frac{b_lb_j}{(b_l+b_j)^2+|\arg(\lambda_l/\lambda_j)|^2}=o(1),\\
\zeta_j&=\langle g_j,v_j\rangle=\sqrt{1-|\lambda_j|^2}\,v_j(\bar\lambda_j)
 =\prod_{l\ne j}h_l(\bar\lambda_j).
\end{align*}
Hence $\norm{v_j-\zeta_j g_j}_{H^2}^2=1-|\zeta_j|^2\to0$. Set $\omega_j=\bar\lambda_j/|\lambda_j|$, $c_j=\bar\zeta_j/\omega_j$ and $k=2m+1+p$. By \eqref{eq:pair} and $|y_k|\le1$,
\begin{align*}
 \zeta_j|\lambda_j|^p\sum_{m\ge0}|g_j[m]|^2y_k\omega_j^{-(2m+p)}&\to1,\\
 \sum_{m\ge0}|g_j[m]|^2|y_k-c_j\omega_j^k|^2
 &\le2-2\mathrm{Re}\left(\zeta_j\sum_{m\ge0}|g_j[m]|^2y_k\omega_j^{-(2m+p)}\right)\to0 .
\end{align*}
Fix $R>0$. For $1\le k\le R/b_j$ both parity classes have weights $|g_j[m]|^2=(1-|\lambda_j|^2)|\lambda_j|^{2m}\gtrsim_R b_j$. The zeroth term contributes $O(b_j)$, so
\begin{equation}\label{eq:tone}
 b_j\sum_{0\le k\le R/b_j}|y_k-c_j\omega_j^k|^2\longrightarrow0.
\end{equation}
For $|a|,|a'|$ bounded above and away from zero and $\theta\in[-\pi,\pi]$,
\[
 \frac1N\sum_{k<N}|a\mathrm e^{\mathrm i k\theta}-a'|^2
 \ge(|a|-|a'|)^2+2|aa'|\left(1-\left|\frac{\sin(N\theta/2)}{N\sin(\theta/2)}\right|\right).
\]
With the quotient defined by continuity at zero, if the left side tends to zero as $N\to\infty$, then $N|\theta|\to0$. Otherwise along a subsequence with $N|\theta|\to c\in(0,\infty]$ the modulus of the quotient tends to $|\sin(c/2)/(c/2)|<1$ (zero at infinity). Thus $a-a'\to0$. If $b_j\asymp b_l$, apply \eqref{eq:tone} with $N=\lfloor1/b_j\rfloor$ to obtain $|\omega_j-\omega_l|=o(b_j)$, a contradiction. Reorder so that $b_1\gg\cdots\gg b_r$.

Adjacent scales also satisfy
\begin{equation}\label{eq:opposite}
 |\omega_i-\omega_{i+1}|=o(b_i)\quad\Longrightarrow\quad c_i+c_{i+1}\to0.
\end{equation}
Under the hypothesis of \eqref{eq:opposite}, $|\bar\lambda_i-\bar\lambda_{i+1}|=O(b_i)$. By the formula for $h_l$,
\begin{align*}
 |h_l(\bar\lambda_i)-h_l(\bar\lambda_{i+1})|
 &\le 2|\bar\lambda_i-\bar\lambda_{i+1}|/b_l=o(1)\quad(l<i),\\
 h_l(\bar\lambda_j)+\omega_l
 &=b_l\frac{\bar\lambda_j+\omega_l}{1-\lambda_l\bar\lambda_j}
 =O(b_l/b_j)\quad(l>j),\\
 h_i(\bar\lambda_{i+1})&=\frac{b_i\omega_i+o(b_i)}{b_i+o(b_i)}=\omega_i+o(1).
\end{align*}
Thus $\zeta_i/\zeta_{i+1}=-\omega_{i+1}/\omega_i+o(1)\to-1$. Use $c_i=\bar\zeta_i/\omega_i$ to conclude.

\paragraph{Roots of the original recurrence}
Let $\mu_j$ be the roots of the minimal polynomial of $T$ and set $a_j=1-|\mu_j|$. Between each adjacent pair $b_i,b_{i+1}$ we claim there is a gap $a$ with $b_{i+1}\ll a\ll b_i$.
\begin{lemma}\label{lem:extrapolation}
Suppose $x_k$ satisfies a recurrence of fixed order $q$ whose roots $\rho_l$ satisfy $|\rho_l|\ge1-O(b)$ as $b\to0$. If $b\sum_{0\le k\le R/b}|x_k|^2\to0$ for each fixed $R>0$, then $\max_{0\le k\le R/b}|x_k|\to0$.
\end{lemma}
\begin{proof}
Let $(\mathcal S x)_k=x_{k+1}$ and $N=\lfloor1/b\rfloor$. For $1\le h\le N$, each $\mathcal S-\rho_l$ divides $\mathcal S^h-\rho_l^h$. Multiplying with multiplicities gives $\prod_l(1-\rho_l^{-h}\mathcal S^h)x=0$. Since $|\rho_l|^{-h}=O(1)$, the coefficients are uniformly bounded and the constant term is one. For $k\le R/b$ each index occurs at most $q$ times, so
\[
 |x_k|^2\le\frac C N\sum_{h=1}^N\sum_{l=1}^q|x_{k+lh}|^2
 \le\frac{Cq}N\sum_{j\le(R+q)/b}|x_j|^2=o(1).
\]
\end{proof}

If no such $a$ lies between $b_i$ and $b_{i+1}$ along the chosen subsequence, every root satisfies either $a\ge c b_i$ for a fixed $c>0$ or $a=O(b_{i+1})$. Finiteness gives a common $c$. Put
\[
 N=\lfloor1/b_i\rfloor,\qquad
 p(z)=\prod_{a_j\ge c b_i}(z-\mu_j^N),\qquad x=p(\mathcal S^N)y.
\]
Since $Nb_i\ge1/2$, the coefficient sum in absolute value of $p$ is at most $2^d$ and $\inf_{|z|=1}|p(z)|\ge(1-\mathrm e^{-c/2})^d$. As $\mathcal S-\mu_j$ divides $\mathcal S^N-\mu_j^N$, we have $\prod_{a_j<c b_i}(\mathcal S-\mu_j)x=0$. For $j=i,i+1$, $Nb_j\le1$. All shifts are at most $dN$. By weighted Cauchy and \eqref{eq:tone},
\begin{align*}
 b_j\sum_{k\le R/b_j}|x_k-c_jp(\omega_j^N)\omega_j^k|^2
 &\le4^d b_j\sum_{k\le(R+d)/b_j}|y_k-c_j\omega_j^k|^2=o(1).
\end{align*}
For $j=i+1$ the error has roots $\omega_{i+1}$ and the remaining $\mu_l$ with $a_l=O(b_{i+1})$. Apply Lemma~\ref{lem:extrapolation} only here with $b=b_{i+1},R=1$. Since $Nb_{i+1}\to0$, the error is uniformly $o(1)$ on $k<N$. For $j=i$ use $Nb_i\to1$ in the mean square estimate to obtain
\[
 \frac1N\sum_{k<N}|c_ip(\omega_i^N)\omega_i^k-c_{i+1}p(\omega_{i+1}^N)\omega_{i+1}^k|^2=o(1).
\]
Since $|p|$ is bounded below on the circle, the geometric sum estimate gives $N|\omega_i-\omega_{i+1}|\to0$ and $c_ip(\omega_i^N)-c_{i+1}p(\omega_{i+1}^N)\to0$. Hence
\[
 |p(\omega_i^N)-p(\omega_{i+1}^N)|\le d2^dN|\omega_i-\omega_{i+1}|=o(1)
 \quad\Longrightarrow\quad c_i-c_{i+1}\to0 ,
\]
contradicting \eqref{eq:opposite} and $|c_i|\to1$.

If all $a_j=O(b_1)$, Lemma~\ref{lem:extrapolation} gives $|c_1|=|y_0-c_1|\to0$. If all $a_j\ge cb_r$, take $N=\lfloor1/b_r\rfloor$ and eliminate all roots. Then $x=0$ while $|c_rp(\omega_r^N)|$ stays bounded away from zero, contradicting the mean square estimate. Since $d=r+1$, each of the two outer and $r-1$ inner scale regions contains exactly one simple root. Thus
\begin{equation}\label{eq:interlace}
 a_0\gg b_1\gg a_1\gg b_2\gg\cdots\gg b_r\gg a_r.
\end{equation}

\paragraph{Phase restrictions}
With $\xi=\bar\mu_r/|\mu_r|$, rotate $\mu_j,\omega_i$ together to make $\mu_r>0$ and replace $y_k$ by $\xi^ky_k$, preserving \eqref{eq:tone} and \eqref{eq:opposite}. Write $y_k=\sum_{j=0}^r A_j\mu_j^k$ and set $N_i=\lfloor1/b_i\rfloor$. By \eqref{eq:interlace},
\[
 |\mu_j|^{N_i}\le\mathrm e^{-a_jN_i}\to0\quad(j<i),\qquad
 0\le1-|\mu_j|^{N_i}\le N_i a_j\to0\quad(j\ge i).
\]
If $D=\max_j|A_j|\to\infty$ along a subsequence, $|y_{N_i}|\le1$ gives
\[
 \frac{|A_i\mu_i^{N_i}|}{D}
 \le\frac1D+\sum_{j<i}|\mu_j|^{N_i}+\sum_{j>i}\frac{|A_j|}{D}.
\]
Descending from $i=r$ to $1$ yields $A_i/D\to0$, contradicting $A_0=-\sum_{i\ge1}A_i$ and the definition of $D$. Thus $A_j=O(1)$.

Put $s_i=\sum_{j=i}^r A_j$ and $\theta_j=\arg\mu_j$, using zero argument at zero and $0^0=1$. For $j<i$,
$\frac1{N_i}\sum_{k<N_i}|\mu_j|^{2k}\le\frac1{N_i(1-|\mu_j|^2)}=o(1).$
By this bound and \eqref{eq:tone}, the geometric sum estimate at $i=r$ gives $s_r-c_r\to0$ and $|1-\omega_r|=o(b_r)$. For $i=r-1,\ldots,1$ assume $s_j-c_j\to0$ and $|1-\omega_j|+|\theta_j|=o(b_j)$ for $j>i$. Then
\begin{align*}
 \max_{k<N_i}|\mu_j^k-1|&\le N_i(a_j+|\theta_j|)=o(1)\quad(j>i),\\
 \frac1{N_i}\sum_{k<N_i}|s_{i+1}+A_i\mathrm e^{\mathrm i k\theta_i}-c_i\omega_i^k|^2&=o(1).
\end{align*}
Pass to a subsequence with $s_{i+1}\to s_*$ and $A_i\to A_*$, where $|s_*|=1$. If $A_*=0$, then $c_i-c_{i+1}\to0$ and $|1-\omega_i|=o(b_i)$, contradicting \eqref{eq:opposite}. If $|\theta_i|/b_i\to\infty$, then
\[
 1=\lim\frac1{N_i}\sum_{k<N_i}|s_{i+1}+A_i\mathrm e^{\mathrm i k\theta_i}|^2
 =|s_*|^2+|A_*|^2>1 .
\]
If $\theta_i/b_i\to\tau\ne0$ with $\tau$ finite, Riemann sums give
\[
 \int_0^1\bigl(|s_*+A_*\mathrm e^{\mathrm i\tau x}|-1\bigr)^2\,\mathrm dx=0
 \quad\Longrightarrow\quad
 2\mathrm{Re}(\bar s_* A_*\mathrm e^{\mathrm i\tau x})=-|A_*|^2\quad(0\le x\le1),
\]
contradicting $\bar s_* A_*\ne0$. Hence $\theta_i=o(b_i)$. The geometric sum estimate and \eqref{eq:opposite} give $|1-\omega_i|=o(b_i)$, $s_i-c_i\to0$ and $s_i+s_{i+1}\to0$.

For $j>i$, $a_j\ll b_j\ll a_i$ and $\theta_j=o(b_j)$ give $k(a_j+|\theta_j|)=o(1)$ for bounded $ka_i$. For $0\le i<r$ let $\nu_0=1$ and $\nu_i=2$ for $i\ge1$. Uniformly for $ka_i$ in compact subintervals of $(0,\infty)$, the preceding limits and $s_0=0$ yield
\begin{align*}
 \sum_{j<i}|A_j\mu_j^k|&\le\sum_{j<i}|A_j|\mathrm e^{-ka_j}=o(1),\qquad
 \sum_{j>i} A_j\mu_j^k=s_{i+1}+o(1),\\
 y_k&=s_{i+1}\left(1-\nu_i(1-a_i)^k\mathrm e^{\mathrm i k\theta_i}\right)+o(1).
\end{align*}
For $a_i\to0$, squaring and using $|y_k|\le1$, $|s_{i+1}|\to1$ gives $\cos(k\theta_i)\ge\nu_i(1-a_i)^k/2-o(1)$. If $\theta_i/a_i\to\tau\ne0$ is finite, $ka_i\to\pi/|\tau|$ forces the cosine to tend to $-1$. If $|\theta_i|/a_i\to\infty$, then
\[
 0<\tfrac12\nu_i\mathrm e^{-2}-o(1)
 \le a_i\sum_{1\le ka_i\le2}\cos(k\theta_i)
 \le\frac{2a_i}{|1-\mathrm e^{\mathrm i\theta_i}|}\to0 .
\]
Thus $\theta_i=o(a_i)$. If $a_0\to a\in(0,1)$, any limiting argument $\theta$ satisfies $\cos(k\theta)\ge(1-a)^k/2$ for $k\ge1$. For a nonzero principal argument take $k=\lceil\pi/(2|\theta|)\rceil$ to contradict this. If $a_0\to1$, then $|\mu_0-|\mu_0||\le2|\mu_0|\to0$. This proves \eqref{eq:scales}.

\paragraph{Sampling in continuous time}
For $\mathcal R_n^{\mathrm c}(m_\nu)\to2r$ choose $A_\nu$ with $m_{A_\nu}=m_\nu$ and ratio within $1/\nu$ of the supremum. By \eqref{eq:sample} choose $h=h_\nu>0$ with $h\norm{A_\nu}_2<1/\nu$ and ratio error below $1/\nu$. For $T=\mathrm e^{hA_\nu}$ we have $2r-o(1)\le C(T)/M(T)\le\mathcal R_n^{\mathrm d}(m_T)\le2r$.
The exponential is eventually injective on the roots and $h\mathrm e^{h\mu_j}\ne0$ preserves multiplicities. Since $1-\mathrm e^{-ha_j}$ increases with $a_j=-\mathrm{Re}\,\mu_j$, the discrete result gives
\begin{align*}
 \frac{a_{j+1}}{a_j}
 &=(1+o(1))\frac{1-\mathrm e^{-ha_{j+1}}}{1-\mathrm e^{-ha_j}}\to0,\\
 \frac{|\mathrm{Im}(\mu_j-\mu_r)|}{a_j}
 &=(1+o(1))\frac{\mathrm e^{-ha_j}|\mathrm e^{\mathrm i h\mathrm{Im}(\mu_j-\mu_r)}-1|}
 {1-\mathrm e^{-ha_j}}\to0 .
\end{align*}

\begin{proof}[Proof of Corollary~\ref{cor:link}]
Assume $C(T)>1$. Use Appendix~\ref{app:sharp} with the data of section~\ref{sec:degree} and a unit $v$ attaining $\norm{e_0^{\mathrm T}V_*}_2$. Set
\[
 z_k=\norm{ET^kX}_F=\norm{e_0^{\mathrm T}S^kU_0}_2,\qquad
 w_j=\norm{L^jBv}_2^2,\qquad k,j\ge0.
\]
Then $z_0=0$, $z_k\le M(T)$ and $w_j\downarrow0$. Unitarity gives
$\sum_j w_j\le\sum_j\norm{L^jB}_F^2\le r_*$ and $\sum_j\norm{CL^j}_F^2\le r_*$.
Split \eqref{eq:series} by parity and apply Cauchy's inequality to get
\begin{align*}
 C(T)&\le\sum_{j\ge0} z_{2j+1}\norm{CL^j}_F\sqrt{w_j}
       +\sum_{j\ge1} z_{2j}\norm{CL^{j-1}}_F\sqrt{w_j},\\
 C(T)^2&\le 2r_*\sum_{j\ge0} w_j(z_{2j}^2+z_{2j+1}^2).
\end{align*}

Let $\nu_k=\#\{0\le i,j<m:i+j=k\}$, including $\nu_{2m-1}=0$ for pairing. Since $\nu_k\le m$, $\sum\nu_k=m^2$ and $\norm X_F=1$,
\begin{align*}
 \sum_{k=0}^{2m-1}z_k^2
 &=\frac1m\sum_{k=0}^{2m-1}\nu_k z_k^2
    +\sum_{k=0}^{2m-1}(1-\nu_k/m)z_k^2\\
 &\le m\tr(X^{\mathrm H}G_T(m)X)+mM(T)^2
 \le m\bigl(W_T^2+M(T)^2\bigr).
\end{align*}
Set $\delta_m=w_{m-1}-w_m$. By $w_j=\sum_{m>j}\delta_m$ and $\sum_{m\ge1}m\delta_m=\sum_{j\ge0}w_j\le r_*$,
\begin{align*}
 C(T)^2&\le2r_*\sum_{m\ge1}\delta_m\sum_{k<2m}z_k^2
 \le2r_*(W_T^2+M(T)^2)\sum_{m\ge1}m\delta_m\\
 &\le2(d-1)^2\bigl(W_T^2+M(T)^2\bigr).
\end{align*}

The integrand in \eqref{eq:doubleavg} has Lipschitz constant $2\norm A_2\kp(A)^2$ in $u+v$. Left sums give
\[ \sup_{m\ge1}\norm{G_{\mathrm e^{hA}}(m)-G_A(mh)}_2\le4h\norm A_2\kp(A)^2,\qquad \limsup_{h\downarrow0}W_{\mathrm e^{hA}}^2\le W_A^2. \]
Apply the discrete bound for small $h$ preserving the degree and use \eqref{eq:sample} as $h\downarrow0$.

Dividing \eqref{eq:tradeoff} by $2(d-1)^2K^2$ gives $2(1-\varepsilon)^2\le1+W^2/K^2$, as claimed.
\end{proof}

\Needspace{5\baselineskip}
\section{Proof of the discrete spectral margin bounds}\label{app:margin}
\subsection{Weighted sums and the upper bound}
Put $f_0=0$. Assume $C(T)>1$. In the realization of section~\ref{sec:degree} let $v$ be any unit input column. For $f_k=e_0^{\mathrm T}S^kU_0$ and $g_k=CL^{k-1}Bv$ ($k\ge1$), \eqref{eq:series} gives $C(T)\le\sup_v|\sum_{k\ge1}f_kg_k|$.
Unitarity and telescoping yield
\begin{equation}\label{eq:weighted}
 \sum_{k\ge1}\norm{g_k}_2^2\le1,\qquad
 \sum_{k\ge1} k\norm{g_k}_2^2
 =\sum_{i,j\ge0}\norm{CL^i L^j Bv}_2^2
 \le\sum_{j\ge0}\norm{L^j Bv}_2^2\le d-1.
\end{equation}
If $T^d=0$ then $f_k=0$ for $k\ge d$, so $C(T)\le\sqrt{d-1}\,M(T)$.

For related estimates see \cite[preprint, Theorem IV.3]{srw} and \cite[Theorem 2.3]{bz14}. The recurrence gives $f(z)=\sum_{k\ge0}f_kz^k=N(z)/D(z)$ with $D(z)=\prod_j(1-\lambda_jz)$ and $N(z)=\sum_{j<d}N_jz^j$. Put $N^\#(z)=\sum_{j<d}\bar N_j z^{d-1-j}$ and $b(z)=(\prod_j(z-\bar\lambda_j))/D(z)$. On $z=\mathrm e^{\mathrm i t}$ set $\tilde f=b\bar z\,\bar f$ with entrywise conjugation. Differentiating in $t$, the identities
\begin{align*}
\tilde f(z)&=N^\#(z)/D(z),\qquad
 \mathrm{Im}(\dot b\bar b)=\sum_j\frac{1-|\lambda_j|^2}{|1-\lambda_j z|^2}\le\mathcal B,\\
 \mathrm{Im}(\dot f f^{\mathrm H}+\dot{\tilde f}\tilde f^{\mathrm H})
 &=(\mathrm{Im}(\dot b\bar b)-1)\norm f_2^2
\end{align*}
and Parseval's identity give
\[
 2\mathcal B\sum_{k>2\mathcal B}\norm{f_k}_2^2
 \le\sum_{k\ge0}k\Bigl(\norm{f_k}_2^2+\norm{\tilde f_k}_2^2\Bigr)
 \le(\mathcal B-1)\sum_{k\ge0}\norm{f_k}_2^2 .
\]
Averaging yields $d\le\mathcal B\le2d/\delta$. The tail energy beyond $2\mathcal B$ is at most half the total, hence at most the initial energy $(\le(1+\lfloor2\mathcal B\rfloor)M(T)^2)$. By \eqref{eq:weighted}, $\sum_{k\ge1}(d+k)\norm{g_k}_2^2\le2d-1$. Thus by Cauchy's inequality
\begin{align*}
 \sum_{k\ge1}\frac{\norm{f_k}_2^2}{d+k}
 &\le M(T)^2\left(\sum_{1\le k\le2\mathcal B}\frac1{d+k}+\frac{1+2\mathcal B}{d+2\mathcal B}\right),\\
 C(T)^2&\le(2d-1)\sum_{k\ge1}\frac{\norm{f_k}_2^2}{d+k}
 \lesssim dM(T)^2(1+\log(\mathcal B/d)).
\end{align*}
Apply Theorem~\ref{thm:degree} to finish.

\subsection{Lower bound from separated scales}
For fixed Blaschke products and coefficients of $(1-z^2)\phi_a^k$ at fixed $a$ see the preprints \cite[Theorem 1]{bfz} and \cite[Proposition 10]{sz17}. We need uniformity in $a$ to sum over scales. Write $[z^s]$ for coefficient extraction.

\begin{lemma}\label{lem:packet}
Let $1/2\le a<1$, $\tau=1-a$, $\phi_a(z)=(a-z)/(1-az)$ and $p(z)=(1-z^2)^3$. For integers $s\ge7$ and $k\ge1$,
$\left|[z^s]p(z)\phi_a(z)^k\right| \lesssim s^{-1/2}\min\{\sqrt{x},1/\sqrt{x}\},\quad x=k\tau/s$.
\end{lemma}
\begin{proof}
Write $\phi_a(\mathrm e^{\mathrm i t})=\mathrm e^{\mathrm i\psi(t)}$ and $P=\psi'$. For $0\le t\le\pi$,
\[
 P=\frac{1-a^2}{|1-a\mathrm e^{\mathrm i t}|^2}\asymp\frac{\tau}{\tau^2+t^2},\qquad
 -P'=\frac{2a(1-a^2)\sin t}{|1-a\mathrm e^{\mathrm i t}|^4}\gtrsim\tau\sin t .
\]
Take $u=p(\mathrm e^{\mathrm i t})$ or $p(\mathrm e^{\mathrm i t})P/\tau$. The triple zeros of $p$ at the endpoints give $|u|\lesssim\min(t,\pi-t)$ and $|u'|\lesssim1$. Indeed for the second amplitude on $(0,\pi/2]$, $|u|\lesssim t^3/(\tau^2+t^2)$ and $|u^\prime|\lesssim t^2/(\tau^2+t^2)+t^4/(\tau^2+t^2)^2$. Near $\pi$ the denominator stays away from zero. Split $[0,\pi]$ dyadically by distance to the endpoints. On each interval $I$ at distance comparable to $h$ the phase $\varPhi=k\psi-st$ satisfies $-\varPhi''\ge ck\tau h$. With $\lambda=\sqrt{ck\tau h}$ and $E=\{t\in I:|\varPhi'(t)|<\lambda\}$,
\begin{align*}
 |E|&\le2/\lambda,\qquad
 \int_{I\setminus E}\frac{|\varPhi''|}{|\varPhi'|^2}\,\mathrm dt\le2/\lambda,\\
 \left|\int_I u\mathrm e^{\mathrm i\varPhi}\,\mathrm dt\right|
 &\lesssim h|E|+\frac{h+\int_I|u'|\,\mathrm dt}{\lambda}
 +h\int_{I\setminus E}\frac{|\varPhi''|}{|\varPhi'|^2}\,\mathrm dt
 \lesssim\sqrt{\frac{h}{k\tau}} .
\end{align*}
The second line follows by integration by parts on $I\setminus E$. Summing over dyadic $h$ and including negative arguments gives
\[
 \left|\int_{-\pi}^{\pi}u(t)\mathrm e^{\mathrm i\varPhi(t)}\,\mathrm dt\right|
 \lesssim(k\tau)^{-1/2},\qquad
 |[z^s]p\phi_a^k|\lesssim(k\tau)^{-1/2}=(sx)^{-1/2}.
\]

Since $s>6$, $[z^s]zp'=0$. Differentiate with $z\,\mathrm d/\mathrm dz$ and use $u=pP/\tau$ in the second term to get
\begin{align*}
 s[z^s]p\phi_a^k
 &=[z^s]zp'(\phi_a^k-1)+\frac{k\tau}{2\pi}
 \int_{-\pi}^{\pi}u(t)\mathrm e^{\mathrm i\varPhi(t)}\,\mathrm dt,\\
 \max_{|z|=1}|zp'(z)(\phi_a(z)^k-1)|
 &\le\max_{|z|=1}\left(|p'(z)|\min\{2,2k\tau/|1-az|\}\right)\lesssim\min\{1,k\tau\}.
\end{align*}
Here $|\phi_a-1|\le2\tau/|1-az|$ and $p'(1)=0$. Thus $|[z^s]p\phi_a^k|\lesssim\sqrt{k\tau}/s=\sqrt{x/s}$.
\end{proof}

\begin{proof}[Lower bound in Theorem~\ref{thm:margin}]
First let $d\ge8$ and $\delta\le1/2$. Put
\[
 m=\min\{\lfloor d/8\rfloor,\lfloor\log_2(1/\delta)\rfloor\},\quad
 s=\lfloor d/m\rfloor-1,\quad a_j=1-2^{-j}\quad(1\le j\le m).
\]
Let $J$ be the forward shift of order $s+1$ with $Je_i=e_{i+1}$ for $0\le i<s$ and $Je_s=0$. Set
$R=\bigoplus_{j=1}^m\phi_{a_j}(J),\quad \mathcal F_j(f)=[z^s]p(z)f(\phi_{a_j}(z))$.
Since $\phi_{a_j}'(0)\ne0$, each block has minimal polynomial $(z-a_j)^{s+1}$. For arbitrary signs $\epsilon_j=\pm1$, Lemma~\ref{lem:packet} gives
\begin{equation}\label{eq:packet}
 \sup_{k\ge0}\left|\sum_j\epsilon_j\mathcal F_j(z^k)\right|\lesssim s^{-1/2},
\end{equation}
since $k2^{-j}/s$ halves at each step and $\mathcal F_j(1)=0$. Put

\[
 w_a(z)=\frac{(1-a)(1+a)^2(1-z)}{(1-az)^2},\qquad
 q_j(z)=w_{a_j}(z)\phi_{a_j}(z)^s,\quad q=\sum_j\epsilon_j q_j.
\]
On the circle $w_a(1)=0$ and $|w_a(z)|\lesssim\min\{|1-z|/\tau,\tau/|1-z|\}$ for $z\ne1$. Split at $2^{-j}\asymp|1-z|$ and sum both geometric tails to get $\max_{|z|=1}|q(z)|\lesssim1$. Since $\phi_a\circ\phi_a=z$, independent uniform signs give
\begin{align*}
 \mathcal F_j(q_j)&=[z^s]p(z)w_{a_j}(\phi_{a_j}(z))z^s=p(0)w_{a_j}(a_j)=1,\\
 \mathbb E\sum_j\epsilon_j\mathcal F_j(q)
 &=\sum_{i,j}\mathbb E(\epsilon_i\epsilon_j)\mathcal F_j(q_i)=m.
\end{align*}
Fix signs making the sum at least $m$. Stack copies of $e_0$ into $\hat v$ and concatenate $\epsilon_j e_s^{\mathrm T}p(J)$ into $\hat u^{\mathrm T}$. Then $\hat u^{\mathrm T}\hat v=0$ and $\hat u^{\mathrm T}f(R)\hat v=\sum_j\epsilon_j\mathcal F_j(f)$. Normalize $\hat u,\hat v$ to $u,v$ and form $T_\ell=V_\ell RV_\ell^{-1}$. The von Neumann inequality and uniform polynomial approximation give $\norm{q(T_\ell)}_2\le C(T_\ell)\max_{|z|=1}|q(z)|$.

Here $\sup_k|\hat u^{\mathrm T}R^k\hat v|>0$ by the power series of $q$ and the positive lower bound. Since $\sup_k\norm{R^k}_2<\infty$, \eqref{eq:scaling} holds uniformly for all powers. Canceling the normalization factors and using \eqref{eq:packet} yields
\[
 \liminf_{\ell\to\infty}\frac{C(T_\ell)}{M(T_\ell)}
 \ge\frac{|\hat u^{\mathrm T}q(R)\hat v|}{\max_{|z|=1}|q(z)|\sup_k|\hat u^{\mathrm T}R^k\hat v|}
 \gtrsim m\sqrt s\asymp\sqrt{d\min\{d,1+\log(1/\delta)\}} .
\]
If $r_0=d-m(s+1)>0$, adjoin a nilpotent shift of order $r_0$ to add the factor $z^{r_0}$. Adjoining $\tfrac12 I_{n-d}$ preserves degree since $a_1=1/2$. Both blocks are contractions, so neither optimum changes. For $d<8$ use $J_d\oplus0_{n-d}$ since the target is at most seven.

For $\delta>1/2$ use the shift $J$ of order $d$, $Je_i=e_{i+1}$ for $0\le i<d-1$, $Je_{d-1}=0$. Take $m=2^j\le d-1<2m$. In the Rudin and Shapiro recursion~\cite{balister} set $P_0=Q_0=1$, $P_{i+1}=P_i+z^{2^i}Q_i$, $Q_{i+1}=P_i-z^{2^i}Q_i$.
Put $q=zP_j=\sum_{k=1}^m\epsilon_kz^k$ and $u=q(J)e_0/\sqrt m$. On $|z|=1$,
\begin{align*}
 |q|^2&\le|P_j|^2+|Q_j|^2=2^j(|P_0|^2+|Q_0|^2)=2m,\\
 \max_{k\ge0}|u^{\mathrm T}J^ke_0|&=m^{-1/2},\qquad u^{\mathrm T}q(J)e_0=\sqrt m,\\
 F^{\mathbb F}_{n,d}(\delta)&\ge\frac{\sqrt m}{m^{-1/2}\sqrt{2m}}=\sqrt{m/2}\ge\tfrac12\sqrt{d-1}.
\end{align*}
The last line follows from \eqref{eq:scaling} and the von Neumann inequality after adjoining zeros. Since $1+\log(1/\delta)\le1+\log 2$, this suffices. At $\delta=1$, \eqref{eq:weighted} gives $F^{\mathbb F}_{n,d}(1)\le\sqrt{d-1}$.
\end{proof}

\section{Bit complexity of the peak algorithms}\label{app:alg}
\begin{lemma}\label{lem:point}
In polynomial time we can find positive integers $H,D_0,F$ such that the peaks occur in $[0,H]$ and $\{0,\ldots,H\}$, respectively, both peaks are bounded by $D_0$, and the input norm is at most $F$. At $t\in\mathbb Q_{\ge0}$ or $k\in\mathbb Z_{\ge0}$ we can compute $\mathrm e^{tA}$ or $T^k$ within $2^{-p}$ in spectral norm in time polynomial in $L,p$ and the bit length of the time.
\end{lemma}
\begin{proof}
For $\mathcal L_A^*(P)=-A^{\mathrm H}P-PA$, solve $\mathcal L_A^*(P_0)=I$ or $\mathcal L_T^*(P_0)=I$. Stability gives a unique positive definite solution. Rational elimination gives polynomial bit lengths for $P_0$ and its inverse. Entry bounds give positive integers $D_0\ge\sqrt{\kappa_2(P_0)}$, $J\ge\norm{P_0}_2$ and $F$. Since
\begin{align*}
 A^{\mathrm H}P_0+P_0A&=-I\preceq-P_0/J
 &&\Longrightarrow\quad\norm{\mathrm e^{tA}}_2\le D_0\mathrm e^{-t/(2J)},\\
 T^{\mathrm H}P_0T&=P_0-I\preceq(1-1/J)P_0
 &&\Longrightarrow\quad\norm{T^k}_2\le D_0\mathrm e^{-k/(2J)}
\end{align*}
we may take $H=2JD_0$.

Choose the least integer $a\ge0$ with $tF\le2^a$. Count only $l=a$ squarings or the $l$ products of binary powering from exact $I,T$ (return $I$ for $k=0$). Put $\xi=2^{-p}(2D_0+2)^{-l-1}$. For $tA/2^a=B/D$ with integer numerator and positive denominator, evaluate the Taylor sum exactly with $3/(q+1)!\le\xi$. Since $\norm{B/D}_2\le1$, the tail is at most $\mathrm e/(q+1)!\le\xi$. The sum has norm below three and $D^q q!$ has $O(q\log(2Dq))$ bits, so numerators also have polynomial length for the least such $q$. Round each subsequent product entry within $\xi/n$. Exact factors have norm at most $D_0$, so the largest error obeys
\[
 \varepsilon_0\le\xi,\quad \varepsilon_{j+1}\le2D_0\varepsilon_j+\varepsilon_j^2+\xi
 \quad\Longrightarrow\quad\varepsilon_j\le(2D_0+2)^j\xi<2^{-p}\quad(j\le l).
\]
Rounded products need $O(\log(n/\xi))$ fractional bits and integer parts at most $D_0+1$ in modulus.
\end{proof}

\begin{proof}[Proof of Theorem~\ref{thm:average}]
The point estimate in \cite[section 2, (3)]{beshift} uses an orthonormal basis. Here a trace gives a double average computable by two Lyapunov solves. For unit $x,y$ use uniform probability on $[0,t]$ and counting measure on $m$ points, respectively, with
\[
 \mathcal K(u,v)=y^{\mathrm H}\mathrm e^{(u+t-v)A}x,\quad
 K_{ij}=\frac1m y^{\mathrm H}T^{i+m-1-j}x\quad(0\le i,j<m).
\]
Expansion in the first $d$ powers bounds each rank by $d$. Take traces on the diagonal of these finite sums of separable kernels. Reflect the second variable only in the squared norms to obtain
\begin{align*}
 |y^{\mathrm H}\mathrm e^{tA}x|^2&=|\tr\mathcal K|^2\le d\norm{\mathcal K}_{\mathrm{HS}}^2
 \le d\,x^{\mathrm H}G_A(t)x\le dW_A^2,\\
 |y^{\mathrm H}T^{m-1}x|^2&=|\tr K|^2\le d\norm K_F^2
 \le d\,x^{\mathrm H}G_T(m)x\le dW_T^2 .
\end{align*}
The reverse bounds follow from \eqref{eq:doubleavg} and \eqref{eq:doubleavgd}.

Solve $(\mathcal L_A^*)^2(P_A)=(\mathcal L_T^*)^2(P_T)=I$ by rational elimination. Differentiating $\mathrm e^{uA^{\mathrm H}}P\mathrm e^{uA}$ or differencing $(T^i)^{\mathrm H}PT^i$ replaces $P$ by $-\mathcal L_A^*(P)$ or $-\mathcal L_T^*(P)$. Integrating or summing twice gives
\begin{align*}
 t^2G_A(t)&=P_A-2\mathrm e^{tA^{\mathrm H}}P_A\mathrm e^{tA}+\mathrm e^{2tA^{\mathrm H}}P_A\mathrm e^{2tA},\\
 m^2G_T(m)&=P_T-2(T^m)^{\mathrm H}P_TT^m+(T^{2m})^{\mathrm H}P_T T^{2m}.
\end{align*}
Use Lemma~\ref{lem:point} for both evaluations with error $\xi\le1$. Expanding the quadratic forms for $(s,G,P)=(t,G_A,P_A),(m,G_T,P_T)$ gives
\[
 s^2\norm{\hat G-G}_2\le(2+1)(2D_0\xi+\xi^2)\norm P_2\le3(2D_0+1)\xi\norm P_2 .
\]
For rational $P_+\ge\norm P_2$ from entry bounds, choose dyadic $\xi\le\min(1,s^2E/[3(2D_0+1)P_+])$, $E=2^{-2p-4}$, by rounding down to a power of two. Then $\norm{\hat G-G}_2\le E$. Hence $\sqrt{\max(0,\lambda_{\max}(\hat G))}$ differs from $w(s)=\sqrt{\norm{G(s)}_2}$ by at most $\sqrt E$ by eigenvalue perturbation. Bisect on $[0,D_0+1]$ to width $2^{-p-1}$, testing $\hat G\preceq z^2I$ by rational inertia and returning zero if feasible there. Total error is below $2^{-p}$.

Set $\alpha=\eta/8$. Use $s_j=\alpha(1+\alpha)^j/(2FD_0)$ from $j=0$ through the first $s_j\ge H$. Bit lengths are $O((j+1)\operatorname{bits}(\alpha)+\log(2FD_0))$. For integers use $1$ through $\lceil2/\alpha\rceil$, then $m\mapsto\lfloor(1+\alpha)m\rfloor$ to cover $H+1$. Subsequent ratios are at least $1+\alpha/2$, so both grids have polynomial size in the stated parameters.

We have $W\ge1$ since $G_A(0+)=G_T(1)=I$. For $s\ge H$, the decay estimates give $w_A(s)\le JD_0/s$ by integration and $w_T(s)\le D_0/[s(1-\mathrm e^{-1/J})]\le2JD_0/s$ by summation. For $s<s_0$, $\norm{\mathrm e^{uA}}_2\le1+uFD_0$ gives $w_A(s)\le1+\alpha$. Estimate each grid value of $w$ within $\alpha/2$, add $\alpha/2$ and maximize with one to obtain $V$. Put $L_{\rm low}=\max(1,V-\alpha)$. Each adjusted value lies in $[w(s),w(s)+\alpha]$. Rounding up to $s^\prime\le(1+\alpha)s$ gives $w(s)\le(1+\alpha)w(s^\prime)$ by monotonicity of $s^2G(s)$. Thus
\[
 L_{\rm low}\le W\le(1+\alpha)V\le(1+\alpha)^2L_{\rm low}.
\]
Since $V\le K+\alpha$, rounding $(1+\alpha)\sqrt d\,V$ up within $\alpha$ to $U$ gives for rational $z$
\begin{align*}
 K\le(1+\alpha)\sqrt d\,V&\le U\le(1+\alpha)\sqrt d\,(K+\alpha)+\alpha\le(1+\eta)\sqrt d\,K,\\
 d^{1/4}\le z\le(1+\alpha)d^{1/4}&\quad\Longrightarrow\quad
 K/((1+\eta)d^{1/4})\le U/z\le(1+\eta)d^{1/4}K .
\end{align*}
Rational bisection gives both roundings in polynomial time.
\end{proof}

\Needspace{5\baselineskip}
\section{Hardness of threshold testing and approximation}\label{app:hard}
\subsection{Amplification of signs and phases}
We use \cite{ts} and the amplification in \cite[preprint, Lemma 4.11 and Theorem 4.13]{jm}. Words count labels with multiplicity.

\begin{lemma}\label{lem:walk}
Fix even $b\ge10$ and set $\eta_b=2^{-b}$. In time polynomial in $R=m^2$ we can deterministically enumerate $N$ words $w$ on $R$ symbols with length $t\in b\mathbb N_{>0}$, $t=O_b(1+\log R)$ and $4N\le2^{(2b+O(\log b))t}$. For a function $f$ on the outer vertices put
$A(f)=N^{-1}\sum_w\prod_{i=0}^{t-1}f(w_i)$.
The same words satisfy
\begin{align*}
 |f|=1,\quad|\mathbb E f|\le\eta_b^2/2
 &\quad\Longrightarrow\quad |A(f)|\le2^{-(b-3)t},\\
 f\in\{-1,1\}^{R},\quad\mathbb E f\ge1-\eta_b^2/2
 &\quad\Longrightarrow\quad A(f)\ge2^{-t/2}.
\end{align*}
\end{lemma}
\begin{proof}
On $\mathbb Z_m^2$ sum the permutation matrices of $(x,y)\mapsto(x+2y+c,y),(x,y+2x+c)$ for $c=0,1$ and their inverses to obtain $B$. Let $J$ project onto constants. By \cite[Construction 8.1, Theorem 8.2]{hlw}, $\sigma(B|_{\ker J})\subset[-8,5\sqrt2]$, so
\[
 h=40b,\quad X=((8I+B)/16)^h,\quad
 \norm{X-J}_2\le((8+5\sqrt2)/16)^h<6^{-b}\le\eta_b^2/4 .
\]
Label the $2^{4h}$ permutations averaging to $X$ by $\mathbb F_2^{4h}$.

On $G=(\mathbb F_2^{4h})^b$ let $P$ project onto constants and let $Y$ average $q=4(4hb+1)2^{2b}$ independent uniform translations $g_j$. Each fixed nontrivial character gives independent uniform signs, so
\[
 \Pr\Bigl\{\norm{Y-P}_2>\eta_b\Bigr\}
 \le2|G|\mathrm e^{-q\eta_b^2}(\cosh\eta_b)^q
 \le2^{4hb+1}\mathrm e^{-q\eta_b^2/2}<1 .
\]
Exhaustive search on integer character sums finds such $Y$ at cost depending only on $b$. On $\mathbb C^R\otimes\mathbb C^{|G|}$ extend $J,X$ by tensoring on the right with the identity, and $P,Y$ on the left. Thus $JP=ee^{\mathrm H}$ for the normalized constant $e$.

Enumerate all starts and translation labels. Step $i$ records outer vertex $w_{i-1}$, applies $D=(\bigoplus_v f(v))\otimes I$, translates inside, then permutes outside by the updated coordinate $1+((i-1)\bmod b)$ via $S_i$. Taking the least positive multiple $t$ of $b$ with $2^t\ge4R|G|$,
\begin{align*}
 t&=b\lceil b^{-1}\log_2(4R|G|)\rceil,& 4N&=4R|G|q^t\le(2q)^t,\\
 L_i&=S_iYD=S_iDY,& A(f)&=\langle e,L_t\cdots L_1e\rangle .
\end{align*}
Between two projections $P$, condition on the translations. In $l\le b$ successive steps the labels read distinct initial coordinates plus fixed offsets. The right projection makes them independent and uniform, the left averages out the final inner state. Thus $PL_{i+l-1}\cdots L_iP=(XD)^lP$. If $|\mathbb E f|\le\eta_b^2/2$, then
\[
 JDJ=(\mathbb E f)J,\qquad
 \norm{(XD)^2}_2\le2\norm{X-J}_2+|\mathbb E f|\le\eta_b^2 .
\]
Write $L_i=U_iP+R_i$ with $U_i=S_iD$, $R_i=U_i(Y-P)$. For first and last projections at $i<j$, summing all intermediate choices gives $U_jPL_{j-1}\cdots L_iP=U_j(XD)^{j-i}P$ since $L_iP=U_iP$. For $i=j$ use $U_iP$. Thus
\begin{align*}
 L_b\cdots L_1
 &=R_b\cdots R_1+\sum_{1\le i\le j\le b}
 R_b\cdots R_{j+1}U_j(XD)^{j-i}P R_{i-1}\cdots R_1,\\
 \norm{L_b\cdots L_1}_2
 &\le\eta_b^b+\sum_{1\le i\le j\le b}\eta_b^{b-j+i-1+2\lfloor(j-i)/2\rfloor}
 \le(b+1)^2\eta_b^{b-2}\le2^{-b(b-3)}.
\end{align*}
Each exponent is at least $b-2$ and $(b+1)^2\le2^b$. Repeating $t/b$ periods gives $|A(f)|\le2^{-(b-3)t}$.

For signs with $\mathbb E f\ge1-\eta_b^2/2$, $\norm{De-e}_2^2=2(1-\mathbb E f)\le\eta_b^2$. Put $Z=L_{i+1}L_i$. If $u\perp e$, write $Du=\beta e+u_0$ with $u_0\perp e$, $|\beta|=|\langle De-e,u\rangle|\le\eta_b\norm u_2$. Since $PS_iP=XP$, $JPu=0$ and $YS_iYe=e$,
\begin{align*}
 \norm{YS_iYu}_2&\le\Bigl(2\norm{Y-P}_2+\norm{X-J}_2\Bigr)\norm u_2,\\
 \norm{Zu}_2&=\norm{YS_iYDu}_2\le(3\eta_b+\eta_b^2/4)\norm u_2\le4\eta_b\norm u_2,\\
 \norm{Ze-e}_2&\le\norm{L_ie-e}_2+\norm{L_{i+1}e-e}_2\le2\eta_b .
\end{align*}
For real $\alpha e+u$ with $u\perp e$, $\norm u_2\le\alpha$, write $Z(\alpha e+u)=\alpha'e+u'$ with $u'\perp e$. Then
\[
 (\alpha'-\alpha)^2+\norm{u'}_2^2\le(6\eta_b\alpha)^2
 \quad\Longrightarrow\quad \norm{u'}_2\le\alpha/2\le\alpha' .
\]
Starting at $e$ gives $\alpha_0=1$, $\alpha_{j+1}\ge\alpha_j/2$, hence $A(f)=\alpha_{t/2}\ge2^{-t/2}$.
\end{proof}

\subsection{Trigonometric polynomials and matrices}
Fix $b$ as in Lemma~\ref{lem:walk}. For $m_0$ ternary parity equations with rational $w_j\ge0$, $\sum_jw_j=1$, put $S_w(x)=\sum_jw_j\mathbf1\{\text{equation }j\text{ holds}\}$. For sign assignments $x$ and $\gamma=\eta_b^2/64$, distinguishing the two promises on the left below is NP hard~\cite[proof of Theorem 5.4, pp. 821--822]{hastad}. Round $Mw_j$ down for $M=m_0/\gamma$, distributing remaining copies by largest remainders. The uniform score $S$ then satisfies $\norm{S_w-S}_\infty\le m_0/M=\gamma$, whence
\begin{align*}
 \max S_w\ge1-\gamma&\ \Longrightarrow\ \max S\ge1-2\gamma,\\
 \max S_w\le(1+\gamma)/2&\ \Longrightarrow\ \max S\le(1+3\gamma)/2 .
\end{align*}
Cancel even powers in equation $j$ to get $\prod_{i\in I_j}x_i=\sigma_j$, $|I_j|\in\{1,3\}$. Use all eight sign triples, taking their first $|I_j|$ entries as $\xi_i$ in order. Give each label multiplicity $8M$ so $R=(8M)^2$. Put
\[
 f_\theta(j,\xi)=\sigma_j\exp\left(\mathrm i\sum_{i\in I_j}\xi_i\theta_i\right),\qquad
 \mathbb E f_\theta=\frac1M\sum_{j=1}^M\sigma_j\prod_{i\in I_j}\cos\theta_i .
\]
The mean is multiaffine and odd in the cosines, so $\max_\theta|\mathbb E f_\theta|=2\max S-1$. In the affirmative case take optimal Boolean angles $\theta_i\in\{0,\pi\}$. Then
\begin{align*}
 \text{yes}\quad &f_\theta\in\{-1,1\}^R,\qquad \mathbb E f_\theta\ge1-4\gamma\ge1-\eta_b^2/2,\\
 \text{no}\quad &\max_\theta|\mathbb E f_\theta|\le3\gamma\le\eta_b^2/2 .
\end{align*}

For each word $w$ multiply its equation signs to get $\tau_w$ and sum its signed frequency vectors to get $r_w$, extended by zero at a new angle $\theta_0$. Then
\[
 g(\theta)=\mathrm{Re}[(1-\mathrm e^{\mathrm i\theta_0})A(f_\theta)/2]
 =\frac1{2N}\sum_w\tau_w[\cos(r_w^{\mathrm T}\theta)-\cos((r_w+e_0)^{\mathrm T}\theta)].
\]
Index these terms by signs $\tilde\sigma_j$ and frequencies $l_j$, retaining repetitions. Then $\sum_j\tilde\sigma_j=0$, $\norm{l_j}_1\le3t+1$. Lemma~\ref{lem:walk} gives $|g|\le v_0=2^{-(b-3)t}$ everywhere for negative instances and $g\ge u_0=2^{-t/2}$ at optimal Boolean angles and $\theta_0=\pi$ for affirmative ones.

Let $Q_\theta$ be the direct sum of the $2N$ rotations by $l_j^{\mathrm T}\theta$. Take
\[
 u_j=\frac{1}{\sqrt{2N}}\begin{bmatrix}\tilde\sigma_j\\0\end{bmatrix},\qquad
 v_j=\frac{1}{\sqrt{2N}}\begin{bmatrix}1\\0\end{bmatrix},\qquad
 u^{\mathrm T}v=0,\quad u^{\mathrm T}Q_\theta v=g(\theta).
\]
For $\ell=100/v_0$, orthonormality gives $W^{\pm1}=I\pm\ell vu^{\mathrm T}$. These are rational since $(vu^{\mathrm T})_{2i-1,2j-1}=\tilde\sigma_j/(2N)$ with all other entries zero. Thus
\begin{equation}\label{eq:shear}
\begin{aligned}
 WQ_\theta W^{-1}
 &=Q_\theta+\ell(vu^{\mathrm T}Q_\theta-Q_\theta vu^{\mathrm T})-\ell^2g(\theta)vu^{\mathrm T},\\
 \Bigl|\ell^{-2}\norm{WQ_\theta W^{-1}}_2-|g(\theta)|\Bigr|
 &\le 2/\ell+1/\ell^2<3v_0/100 .
\end{aligned}
\end{equation}

\Needspace{6\baselineskip}
\subsection{Encoding time}
\begin{proof}[Proof of Theorem~\ref{thm:hard}]
Drop unused variables, leaving $m_\theta\le3M+1$ angles. Renumber angles $1,\ldots,m_\theta$ and set $B=\lceil10^4(3t+1)/v_0\rceil$, $H_*=16B^{m_\theta}$ and $\delta=v_0/(100H_*)$. Use speeds $B^{-i}$ and discrete angles $2\arctan(B^{-i})$ with rational rotations
\[
 Q(c)=\frac1{1+c^2}\begin{bmatrix}1-c^2&-2c\\2c&1-c^2\end{bmatrix},
 \qquad Q_i=Q(B^{-i}).
\]
For either choice of $\alpha_i\in[B^{-i},2B^{-i}]$ and any target $\theta$, start at $k_{m_\theta+1}=0$ and take residues in $[0,2\pi)$:
\begin{align*}
 0\le k_i-k_{i+1}
 &=\left\lfloor\frac{(\theta_i-k_{i+1}\alpha_i)\bmod 2\pi}{\alpha_i}\right\rfloor\le8B^i,
 \qquad k=k_1\le H_*,\\
 \min_{z\in\mathbb Z}|k\alpha_i-\theta_i-2\pi z|
 &\le2B^{-i}\left(1+8\sum_{j<i}B^j\right)\le34/B .
\end{align*}
Thus some integer time gives cosine errors at most $34(3t+1)/B<v_0/100$.

Let $J$ generate plane rotations at speeds $\sum_i l_{ji}B^{-i}$. In dimension $n=4N$ put
\[
 Q=\bigoplus_{j=1}^{2N}\prod_i Q_i^{l_{ji}},\qquad
 A=W(J-\delta I)W^{-1},\qquad T=(1-\delta)WQW^{-1}.
\]
With $\theta_c(s)=(sB^{-i})_i$ and $\theta_d(k)=(2k\arctan B^{-i})_i$ we have
\[
 \mathrm e^{sA}=\mathrm e^{-\delta s}WQ_{\theta_c(s)}W^{-1},\qquad
 T^k=(1-\delta)^kWQ_{\theta_d(k)}W^{-1}.
\]
For negative instances $|g|\le v_0$ uniformly. For affirmative instances the respective times give $g\ge u_0-v_0/100$ and decay factors at least $1-H_*\delta=1-v_0/100$. By \eqref{eq:shear} and $|g|\le1$,
\begin{align*}
 \text{yes}\quad \ell^{-2}\min\{\kp(A),M(T)\}
 &\ge u_0-(1+1+3)v_0/100\ge u_0/2,\\
 \text{no}\quad \ell^{-2}\max\{\kp(A),M(T)\}
 &\le v_0+3v_0/100\le2v_0 .
\end{align*}
The two witnessing times may differ. Neither is computed. For fixed $b$, $n=4N=R^{O_b(1)}$, $\log B=O(bt+\log(t+1))$ and $H_*$ uses $O(1+m_\theta\log B)$ bits. Each block needs at most $3t+1$ rational rotations of $O(m_\theta\log B)$ bits, with transposes for inverses. Denominator lengths add under products and suffice in sum for a common denominator. Thus forming the dense matrices and the dyadic threshold below takes polynomial time.

Take threshold $(U_0+V_0)/2$ with $U_0=\ell^2u_0/2$, $V_0=2\ell^2v_0$. Fix $0<\varepsilon<1/2$. Since
\[
 \frac{\log_2(U_0/V_0)}{\log_2 n}\ge
 \frac{(b-7/2)t-2}{t\log_2(2q)}
 \ge\frac{b-11/2}{2b+\log_2[8(160b^2+1)]}\longrightarrow\tfrac12\quad(b\to\infty)
\]
we can choose even $b$ with $U_0/V_0>n^{1/2-\varepsilon}$. Test $y\ge U_0$ for upper approximations. For $\varepsilon<1/4$, $U_0/V_0>n^{1/2-2\varepsilon}$ permits the bilateral test $y^2>U_0V_0$.
\end{proof}

\Needspace{7\baselineskip}

\end{document}